\documentclass[12pt,reqno]{amsart}
\usepackage{amsmath,amssymb}
\usepackage[letterpaper,margin=0.9in]{geometry}
\usepackage{microtype}
\usepackage[hidelinks,pdftitle={On the pi-length of finite pi-soluble groups},pdfauthor={Jinbao Li}]{hyperref}

\newtheorem{theorem}{Theorem}[section]
\newtheorem{lemma}[theorem]{Lemma}

\numberwithin{equation}{section}
\allowdisplaybreaks[2]
\title[On the $\pi$-length of finite $\pi$-soluble groups]{On the $\pi$-length of finite $\pi$-soluble groups}

\author[J. Li]{Jinbao Li}
\address{School of Mathematics and Physics, Suqian University, Suqian, Jiangsu 223800, P. R. China}
\email{leejinbao25@hotmail.com}

\date{}
\subjclass[2020]{20D10, 20D20}
\keywords{Finite soluble groups, Hall subgroups, derived length, coprime action}

\begin{document}

\begin{abstract}
We prove that the $\pi$-length of a finite $\pi$-soluble group is at most the derived length of a Hall $\pi$-subgroup. This answers Problem~11.119 of the Kourovka Notebook.
\end{abstract}

\maketitle

\section{Introduction}

All groups considered are finite.

For a set of primes $\pi$, write $\pi'$ for its complement. A $\pi$-group is a group whose order has no prime divisors outside $\pi$. A Hall $\pi$-subgroup is a $\pi$-subgroup whose index has no prime divisors in $\pi$. We denote the largest normal $\pi$-subgroup of $G$ by $O_\pi(G)$. A group $G$ is $\pi$-soluble if each composition factor is either cyclic of prime order in $\pi$ or a $\pi'$-group. Its upper $\pi',\pi$-series starts with $P_0=1$ and is defined by
\[
 Q_i/P_i=O_{\pi'}(G/P_i),\qquad
 P_{i+1}/Q_i=O_\pi(G/Q_i).
\]
The least nonnegative integer $l$ for which $Q_l=G$ is the $\pi$-length $\ell_\pi(G)$. For $\pi=\{p\}$ we write $O_p(G)$, $O_{p'}(G)$ and $\ell_p(G)$. We also write $O_{p',p}(G)$ for the inverse image of $O_p(G/O_{p'}(G))$ in $G$. For a soluble group $H$, let $d(H)$ denote its derived length, with $d(1)=0$.

\begin{theorem}\label{thm:main}
Let $\pi$ be a nonempty set of primes and $G$ a $\pi$-soluble group. If $H$ is a Hall $\pi$-subgroup of $G$, then
\[
\ell_\pi(G)\le d(H).
\]
\end{theorem}

The theorem extends the classical inequality $\ell_p(G)\le d(P)$, where $P$ is a Sylow $p$-subgroup of a finite $p$-soluble group $G$. Hall and Higman proved this inequality for odd primes in 1956 \cite{HH}, and Bryukhanova proved it for $p=2$ \cite{Bryukhanova}.

Shemetkov asked whether this inequality extends to Hall subgroups for arbitrary sets of primes \cite[Problem~11.119]{Kourovka}. Earlier work includes the bound $\ell_\pi(G)\le 2d(H)$ in \cite{CP}. For $2\notin\pi$ the desired inequality follows from \cite{Kaza}, and a stronger result involving nilpotent $\pi$-length appears in \cite[Theorem~1]{MS}. We therefore concentrate on $2\in\pi$.

The main step is to establish a $2$-length bound in the presence of a coprime automorphism. For an automorphism $a$ of $X$, write $[X,a]=\langle x^{-1}x^a:x\in X\rangle$. If $a$ preserves a subgroup $S$, we define $[S,a]$ similarly.

\begin{theorem}\label{thm:relative}
Let $X$ be a finite soluble group, let $a$ be an automorphism of order coprime to $|X|$, and let $S$ be an $a$-invariant Sylow $2$-subgroup of $X$. Then
\[
\ell_2([X,a])\le d([S,a]).
\]
\end{theorem}

Section~\ref{sec:relative} proves Theorem~\ref{thm:relative}. The central step is to use the last two terms of the derived series of a $2$-group to find an elementary abelian normal subgroup in a suitable quotient. Section~\ref{sec:application} establishes the corresponding bound for odd primes in groups of odd order and combines the bounds to prove Theorem~\ref{thm:main}, using towers of prime-power subgroups.

\section{The relative 2-length theorem}\label{sec:relative}

For a group $D$, let $F(D)$ and $\Phi(D)$ denote its Fitting and Frattini subgroups, and write $D^{(0)}=D$ and $D^{(j+1)}=(D^{(j)})'$. If $M$ is a $D$-module and $B\le D$, then $[M,B]$ is the span of all $v^b-v$ with $v\in M$ and $b\in B$. We use the same notation for successive commutators, associated from the left. The contragredient action on the dual $M^*$ gives
\[
 [M,B_1,\ldots,B_t]=0
 \quad\Longrightarrow\quad [M^*,B_t,\ldots,B_1]=0.
\]
Indeed, transposition reverses the order of the products of difference operators, and inversion permutes each $B_i$. We use the same observation for a cyclic group of automorphisms. For any $D$-module $M$,
\[
 [M,D']\le [M,D,D],
\]
because the operators induced by $D$ commute on $M/[M,D,D]$.

If $M$ is an abelian group on which $D$ acts, induction on $j\ge1$ gives
\[
 (M\rtimes D)^{(j)}
 =[M,D,D',\ldots,D^{(j-1)}]\rtimes D^{(j)}.
\]

\subsection{Permutation modules}\label{sec:support}

The following lemma will be used to study a $2$-group that permutes the summands of a module.

\begin{lemma}\label{lem:permutation}
Let $F$ be a faithful transitive permutation $2$-group of derived length $r$, acting on a set $\Omega$.
\begin{enumerate}
\item If $|\Omega|=2^h$, then $r\le h$.
\item If $|\Omega|=2^r$, then the permutation normalizer of $F$ in $\operatorname{Sym}(\Omega)$ is a $2$-group.
\item For every $\alpha\in\Omega$, there are elements
\[
f_j\in F^{(r-j)}\qquad (1\le j\le r)
\]
and a point $\beta\in\Omega$ such that, in the expansion of the product
\[
(f_1-1)(f_2-1)\cdots(f_r-1)
\]
as a sum of $2^r$ ordered products, before collecting equal terms, exactly one term sends $\alpha$ to $\beta$.
\end{enumerate}
\end{lemma}

\begin{proof}
A transitive $2$-group has degree $2^h$ for some $h\ge0$. Part~(1) follows from the iterated wreath-product description of a Sylow $2$-subgroup of $\operatorname{Sym}(\Omega)$.

For (2), the case $r=0$ is clear, so we assume that $h=r>0$. A Sylow $2$-subgroup of $\operatorname{Sym}(\Omega)$ containing $F$ preserves a partition of $\Omega$ into pairs. Hence $F$ preserves this partition. By (1), the action induced by $F$ on the set of pairs has derived length at most $r-1$, so $F^{(r-1)}$ lies in the kernel of this action. By transitivity and nontriviality, and since $F^{(r-1)}\neq 1$ is normal in $F$, its orbits are precisely the pairs. Thus every permutation normalizing $F$ preserves this partition into the orbits of $F^{(r-1)}$. Since the kernel on the pairs is elementary abelian, the induced group on the pairs has derived length $r-1$. The normalizer induces a $2$-group on the pairs by induction, and its kernel on the pairs is a $2$-group. This proves that the full normalizer is a $2$-group.

For (3), we argue by induction on $|\Omega|$. The case $|\Omega|=1$ is clear. For $|\Omega|>1$, choose a partition into pairs as above. The kernel of the action on the pairs is elementary abelian, so the derived length of the induced group is either $r$ or $r-1$. If its derived length is $r$, the product obtained in the quotient may be lifted to $F$. The unique product sending the pair containing $\alpha$ to the target pair sends $\alpha$ to one of its points. Otherwise the induced group has derived length $r-1$. An element of $F^{(r-1)}$ interchanges the two points of the pair containing $\alpha$, and the remaining $r-1$ factors come from the quotient. The unique product mapping the initial pair to the target pair sends its two points to distinct points. Thus exactly one product sends $\alpha$ to either chosen point of the target pair.
\end{proof}

\begin{lemma}\label{lem:summands}
Let $E$ be a $2$-group of derived length $r>0$, and let a cyclic group $\langle a\rangle$ of odd order act on $E$ with $[E,a]=E$. The action on $E$ need not be faithful. Suppose that $W=\bigoplus_i W_i$ is an $E\rtimes\langle a\rangle$-module in characteristic two and that the group permutes the nonzero summands. Assume that
\[
[W,E^{(r-1)},E^{(r-2)},\ldots,E]
\le C_W(E)\cap C_W(a).
\]
Then $E^{(r-1)}$ stabilizes every summand.
\end{lemma}

\begin{proof}
Suppose that $E^{(r-1)}$ moves $W_i$. Then the group induced by $E$ on the orbit $\Omega$ of $W_i$ has derived length $r$. By Lemma~\ref{lem:permutation}(3), we can choose $f_j\in E^{(r-j)}$ so that a nonzero vector $v\in W_i$ gives
\[
 0\ne v(f_1-1)\cdots(f_r-1).
\]
Indeed, exactly one product contributes to one of the summands. This vector has nonzero components in at most $2^r$ summands, all in $\Omega$. Since it is fixed by $E$ and $a$, transitivity implies that every summand in $\Omega$ has a nonzero component and that $a$ preserves $\Omega$. Lemma~\ref{lem:permutation}(1) gives $|\Omega|=2^r$. By part~(2), $a$ acts trivially on $\Omega$, contradicting $E=[E,a]$.
\end{proof}

\subsection{Critical subgroups and their representations}\label{sec:critical}

Throughout this subsection, let $K$ be a finite soluble group with $O_2(K)=1$, acting faithfully on a module $M$ over an algebraically closed field of characteristic two.

\subsubsection{Critical subgroups.}
For each odd prime $q\mid |F(K)|$, fix a characteristic subgroup $Q$ of $O_q(K)$ of exponent $q$ and class at most two such that every nonidentity coprime automorphism of $O_q(K)$ acts nontrivially on $Q$ (see \cite[Theorem 5.3.13]{Goren}). We refer to these subgroups $Q$ as critical subgroups. Consequently, a $2$-subgroup of $K$ centralizing all critical subgroups centralizes $F(K)$. It then lies in $F(K)$, which has odd order, and is therefore trivial.

\subsubsection{Homogeneous components.}

Since $Q$ has odd order, $M$ is completely reducible as a $Q$-module. Write $M$ as the direct sum of its $Q$-isotypic summands, each being the sum of all submodules isomorphic to a given irreducible $Q$-module. Let $M_i$ be one such summand, and let $Q_i$ denote the image of $Q$ on an irreducible constituent of $M_i$. The kernels of the actions on these summands have trivial intersection, because the action of $Q$ is faithful. Every element of $K$ permutes these summands since $Q\triangleleft K$. The stabilizer of $M_i$ acts on $Q_i$ and centralizes $Z(Q_i)$, since the latter acts by scalars. The same statements hold for a linear action of an automorphism of $K$ preserving $Q$. The center is cyclic because the irreducible representation of $Q_i$ is faithful. Since $Q_i$ has exponent dividing $q$ and class at most two, it is either cyclic (possibly trivial) or extraspecial of exponent $q$. In the latter case $Z(Q_i)$ has order $q$, and the commutator defines a nondegenerate alternating form on $Q_i/Z(Q_i)$.

\subsubsection{Quadratic actions.}

Suppose that a $2$-group $A$ normalizes $Q$, stabilizes $M_i$, and acts quadratically on it, that is, $[M_i,A,A]=0$. For elements $x,y$ in the image of $A$ on $M_i$, we have $(x-1)(y-1)=0$. Hence the image is elementary abelian. We claim that its image in $\operatorname{Aut}(Q_i)$ has order at most two. This is immediate in the cyclic case. In the extraspecial case the center-preserving automorphisms project onto the symplectic group on $Q_i/Z(Q_i)$ with odd kernel, the group of inner automorphisms. Thus the image of $A$ is identified with an elementary abelian group of symplectic automorphisms.

The elements of the symplectic image of $A$ admit simultaneous diagonalization with eigenvalues \(\pm 1\). The corresponding simultaneous eigenspaces are mutually orthogonal, and the symplectic form is nondegenerate on each of them. Recall that a Lagrangian subspace is a maximal isotropic subspace equal to its own orthogonal complement. Choose a Lagrangian subspace in each simultaneous eigenspace and let $T_Q$ be the inverse image of their sum in $Q_i$. The group $T_Q$ is abelian, and $Z(Q_i)$ has an $A$-invariant complement in $T_Q$ by complete reducibility over $\mathbb F_q$. Every linear character (weight) of $T_Q$ extending the central character occurs on $M_i$, since the commutator form makes $Q_i/T_Q$ transitive on these weights. Using the chosen complement to identify each Lagrangian with a subgroup, choose a weight nontrivial on the Lagrangian of every eigenspace corresponding to a nontrivial character of $A$. Its stabilizer in $A$ is the kernel of the symplectic action. If the image had order at least four, choose $x,y\in A$ whose images generate a subgroup of order four. For a nonzero vector $v$ of the chosen weight, the four terms in $v(x-1)(y-1)$ belong to distinct weight spaces. This contradicts $[M_i,A,A]=0$.

\subsubsection{Representations of an extraspecial subgroup.}

Suppose that the image of $A$ on $Q_i$ has order two. Then the subgroup $Q_-=[Q_i,A]$ is the extraspecial subgroup corresponding to the nonzero $-1$-eigenspace of the symplectic involution. Indeed $[Q_i,A]$ projects onto that space, and nondegeneracy shows that $Z(Q_i)\le [Q_i,A]$. The stabilizer of $M_i$ in the normalizer of $A$ also normalizes $Q_-$. We describe the irreducible representation of $Q_-$ with the same central character as $M_i$, which we shall call its Heisenberg module.

Write $2b$ for the symplectic dimension of $Q_-/Z(Q_-)$. The group of automorphisms of $Q_-$ that act trivially on its center is the semidirect product of the inner automorphisms and $\operatorname{Sp}_{2b}(q)$. The irreducible module $L$ of the given nontrivial central character has basis $e_t$ indexed by $t\in\mathbb F_q^b$. Two complementary Lagrangians act by translations of the indices and by diagonal characters, respectively. The transitive action on the weights of a maximal abelian subgroup also shows that this irreducible module is unique for the central character. By Schur's lemma $\operatorname{Sp}_{2b}(q)$ acts projectively on $L$, with $-I$ represented by $J:e_t\mapsto e_{-t}$.

\subsubsection{Inversions on orthogonal summands.}
Let $z$ denote the automorphism of $Q_-$ induced by the nontrivial image of $A$. Its centralizer in the group of center-preserving automorphisms maps isomorphically onto the symplectic group. Indeed, in the semidirect product above, $z$ is conjugate by an inner automorphism to the standard lift of $-I$, which inverts the entire group of inner automorphisms. Choose coordinates corresponding to this complement.

For an orthogonal decomposition of $Q_-/Z(Q_-)$ into nonzero nondegenerate spaces $V_j$, the inverse images of the $V_j$ form a central product. Choosing complementary Lagrangians in each $V_j$ gives
\[
 L=\bigotimes_j L_j,\qquad J=\prod_j J_j,
\]
where $J_j$ acts by $e_t\mapsto e_{-t}$ on $L_j$ and trivially on the other factors. It represents the unique lift commuting with $z$ of inversion on $V_j$ and the identity elsewhere. Indeed the translation and diagonal operators in these coordinates act separately on the factors. In particular,
\[
 \operatorname{rank}(J-1)=(q^b-1)/2.
\]

On $M_i=L\otimes N$, where $N$ is the multiplicity space for $Q_-$, we use $J_j$ also for $J_j\otimes 1$. The operator is independent of the choice of coordinates. It belongs to the algebra generated by $Q_-$, which is $\operatorname{End}(L)\otimes 1$ by irreducibility over an algebraically closed field. Two invertible operators in this algebra inducing the same automorphism differ by a scalar. If their squares are the identity, the scalar is $1$ in characteristic two. Thus an isomorphism transporting $Q_-$, $z$ and $V_j$ to their counterparts on another summand transports $J_j$ as well.

If a $2$-group $F$ stabilizes $M_i$ and induces center-preserving automorphisms of $Q_-$ commuting with $z$, its projective action on $L$ lifts to a linear action. Indeed the inverse image of its projective image in $\operatorname{SL}(L)$ has scalar kernel of odd order, so a Sylow $2$-subgroup maps isomorphically onto that image. This gives a linear action of $F$ on $L$ inducing the prescribed automorphisms of $Q_-$. The multiplicity space $N=\operatorname{Hom}_{Q_-}(L,M_i)$ is then an $F$-module and the evaluation map $L\otimes N\to M_i$ is an isomorphism of $F$-modules. Since $N$ has a trivial simple quotient, $L$ is an $F$-quotient of $M_i$. The linear operator on $L$ representing an involution in the symplectic image is its unique involutory representative.

\subsection{A minimal counterexample to Theorem~\ref{thm:relative}}\label{sec:preliminaries}
\pushQED{\qed}

Suppose that Theorem~\ref{thm:relative} is false and choose a counterexample $X$ of least order. Let $S$ be an $a$-invariant Sylow $2$-subgroup of $X$ and write $R=[S,a]$ and $d=d(R)$. For $X_0=[X,a]$, $S\cap X_0$ is an $a$-invariant Sylow $2$-subgroup of $X_0$ and
\[
[S\cap X_0,a]=[S,a]=R.
\]

Since $[X_0,a]=X_0$ by coprime action, minimality gives $X=[X,a]$.

If $O_{2'}(X)\neq 1$, then $X/O_{2'}(X)$ preserves the $2$-length and cannot increase $d([S,a])$, so we may also assume $O_{2'}(X)=1$.

If $R=1$, then $a$ centralizes $S$. Since $O_{2'}(X)=1$, we have $F(X)=O_2(X)\le S$, so $a$ acts trivially on $F(X)$. The action of $a$ on $F(X)$ is trivial, so $[X,a]$ centralizes $F(X)$ and is contained in $F(X)$, by the self-centralizing property of the Fitting subgroup. Since $X=[X,a]$, coprime action gives $X=1$. This settles the case $R=1$.

Let $U=O_2(X)$, $K=X/U$, $P=S/U$, and $E=[P,a]$. We have $d>0$, $K=[K,a]$, and $O_2(K)=1$. By the minimality of $X$, $\ell_2(K)\le d(E)\le d$. Since $\ell_2(X)=1+\ell_2(K)>d$, we have $d(E)=\ell_2(K)=d$.

The action of $K$ on $U/\Phi(U)$ is faithful. Indeed the kernel in $X$ acts on $U$ through a $2$-group by the Burnside basis theorem, and $C_X(U)\le U$ since $U=F(X)$. Thus this normal kernel is contained in $U$.

\subsection{The last two derived subgroups}\label{sec:induction}

Let $V$ be the scalar extension of $U/\Phi(U)$ to an algebraic closure of $\mathbb F_2$, and let $W=V^*$. Write $A=E^{(d-1)}$ and $Y=[W,A]$. Since $R\triangleleft S$, we have $[U,R]\le R$ and $[U,a]\le R$. Successive commutators with $R,R',\ldots,R^{(d-1)}$ lie in $R',R'',\ldots,R^{(d)}=1$, respectively. As $E$ is the image of $R$ in $K$, the corresponding brackets on $V$ vanish. Passing to the dual $W$ reverses their order and gives
\begin{equation}\label{eq:reverse}
[Y,E^{(d-2)},\ldots,E^{(0)},E]
=[Y,E^{(d-2)},\ldots,E^{(0)},a]=0.
\end{equation} 
Here and below an empty descending list of derived subgroups is omitted.

The subgroup $R^{(d-1)}$ is abelian and normal in $S$, so $[U,R^{(d-1)},R^{(d-1)}]=1$. Hence $[W,A,A]=0$, and $A$ is elementary abelian since its action is faithful. Lemma~\ref{lem:summands} therefore shows that $A$ stabilizes every isotypic summand $W_i$ associated with each odd critical subgroup $Q$ of $K$. For each critical subgroup $Q$, write $W=\bigoplus_i W_i$ for the isotypic decomposition. With $Y_i=[W_i,A]$, we have $Y=\bigoplus_i Y_i$.

\subsubsection{The case $d=1$.}

If $d=1$, the space $Y$ is fixed pointwise by $a$, so $a$ stabilizes each $W_i$ for which $Y_i\ne0$. On such a summand $a$ normalizes the image of $E=A$ in the automorphisms of $Q_i$, which has order at most two by Section~\ref{sec:critical}. It therefore centralizes this image. As $E=[E,a]$, the image must be trivial. On every other summand $E=A$ acts trivially and hence centralizes $Q_i$. Thus $E$ centralizes every critical subgroup of $K$, so $E=1$, contradicting $d(E)=1$.

Now we assume $d\ge2$ and write $C=E^{(d-2)}$.

\subsubsection{Centrality of $A$ in $C$.}

Since $[W,A,A]=0$, the action on $Y$ factors through $E/A$, of derived length $d-1$. By \eqref{eq:reverse}, Lemma~\ref{lem:summands} applies to every $E\rtimes\langle a\rangle$-invariant section of $Y$ with a direct sum decomposition permuted by this group. Thus $C$ stabilizes each summand in any such decomposition.

Apply this first to $Y=\bigoplus_i Y_i$, omitting zero summands. Then $C$ stabilizes each $W_i$ for which $Y_i\ne0$, because $Y_i\le W_i$. On each such summand $C$ normalizes, hence centralizes, the image of $A$ in $\operatorname{Aut}(Q_i)$, of order at most two. On every other summand $A$ acts trivially. Thus $[C,A]\le A$ centralizes every critical subgroup, and hence
\begin{equation}\label{eq:central}
[C,A]=1.
\end{equation}

\subsubsection{The inclusion $A\le O_{2',2}(K)$.}

Write $\overline K=K/O_{2'}(K)$, $U_2=O_2(\overline K)$, $K_2=\overline K/U_2$, and let $\overline E,\overline C,\overline A$ denote the images of $E,C,A$ in $\overline K$ and $E_2,C_2,A_2$ for their further images in $K_2$. Let $V_2$ be the scalar extension of $U_2/\Phi(U_2)$ to the algebraic closure of $\mathbb F_2$. The action of $K_2$ on $V_2$ is faithful, by the same argument as in Section~\ref{sec:preliminaries}. Thus $A\le O_{2',2}(K)$ is equivalent to $A_2=1$.

Both $[U_2,\overline E]$ and $[U_2,a]$ lie in $\overline E$. Taking commutators successively with the first $d-2$ terms of the derived series of $\overline E$ gives subgroups of $\overline C$. A further commutator with $\overline A$ is trivial by \eqref{eq:central}. Writing $W_2=V_2^*$ and $Y_2=[W_2,A_2]$, we obtain as before
\begin{equation}\label{eq:second}
[Y_2,E_2^{(d-3)},\ldots,E_2^{(0)},E_2]
=[Y_2,E_2^{(d-3)},\ldots,E_2^{(0)},a]=0.
\end{equation}

For $d\ge3$, combining the two rightmost copies of $E_2$ in the first identity by $[M,F']\le [M,F,F]$ and continuing from right to left gives $[Y_2,C_2]=0$, and for $d=2$ this follows directly since $C_2=E_2$. Also $[W_2,A_2,A_2]=0$ because $[U_2,\overline A]\le\overline A$ and $\overline A$ is abelian. In particular $A_2$ is elementary abelian. For a critical subgroup $Q$ of $K_2$, let $W_2=\bigoplus_i W_{2,i}$ be the isotypic decomposition and let $Q_{2,i}$ be the image of $Q$ on $W_{2,i}$.

An orbit of $A_2$ on these summands has size at most two, since an orbit of size at least four would give two differences with four distinct nonzero components, contrary to $[W_2,A_2,A_2]=0$. If $A_2$ interchanges two summands, the difference of a nonzero vector in one of them under an element interchanging them belongs to $Y_2$ and has exactly these two nonzero components. Since $[Y_2,C_2]=0$, $C_2$ preserves the pair. Its derived subgroup $A_2=C_2'$ must then fix both summands. This contradiction shows that $A_2$ stabilizes every summand.

For $d\ge3$, let $G_0=E_2^{(d-3)}$. The action on $Y_2$ factors through $\widehat E=E_2/C_2$ and $a$, and $[\widehat E,a]=\widehat E$. If $d(\widehat E)=d-2$, equation~\eqref{eq:second} is exactly the hypothesis of Lemma~\ref{lem:summands} for the $\widehat E$-module
\[
Y_2=\bigoplus_i [W_{2,i},A_2].
\]
Hence $\widehat E^{(d-3)}$ stabilizes every nonzero summand $[W_{2,i},A_2]$, and $G_0$ stabilizes every $W_{2,i}$ for which $[W_{2,i},A_2]\ne0$.

If $d(\widehat E)<d-2$, then $\widehat E^{(d-3)}=1$, so $G_0\le C_2$. As $[Y_2,C_2]=0$, the same conclusion follows. If $d=2$, equation~\eqref{eq:second} says directly that $E_2$ and $a$ fix $Y_2$ pointwise, and consequently stabilize every $W_{2,i}$ for which $[W_{2,i},A_2]\ne0$.

We show that $A_2$ centralizes $Q$ by considering its action on each $Q_{2,i}$. Suppose that $A_2$ acts nontrivially on $Q_{2,i}$. In particular, $[W_{2,i},A_2]\ne0$. Let $D$ be the symplectic image of $C_2$ on $Q_-=[Q_{2,i},A_2]$ modulo its center. Then $D'=\langle z\rangle$ with $z=-I$. By Section~\ref{sec:critical}, $W_{2,i}$ has a quotient $L$ as a $C_2$-module on which the action factors through $D$. We also write $z$ for the representing operator on $L$. The image of $[W_{2,i},A_2]$ is $[L,z]$, and hence $[L,z,D]=0$.

If $x\ne z$ is an involution of $D$, its two eigenspaces are nonzero and nondegenerate. Ordering the negative eigenspace first gives
\[
 (x-1)(z-1)=(J_1-1)\otimes(J_2-1)\ne0
\]
on $L$, a contradiction. Thus $z$ is the unique involution of $D$. As $D$ is nonabelian, it contains an element $x$ of order four, and $x^2=z$. Now $(x-1)^3=(z-1)(x-1)=0$. Only Jordan blocks of size three contribute to the rank of $(x-1)^2$, each contributing one. Hence, for $n=\dim L=q^b$,
\[
 (n-1)/2=\operatorname{rank}(x-1)^2\le n/3.
\]
As $n$ is an odd prime power greater than one, $n=3$.

Thus $Q_-$ has order $27$. A Sylow $2$-subgroup of $\operatorname{SL}_2(3)$ is quaternion. If $d\ge3$, the group $G_0$ stabilizes $W_{2,i}$ and normalizes $A_2$, so it acts on $Q_-$. Its symplectic image is metabelian, contradicting the nontrivial action of $A_2=G_0''$. If $d=2$, the automorphism $a$ also normalizes $Q_-$. Its action on $Q_-$ is trivial, since the automorphism group of the extraspecial group of order $27$ has prime divisors only $2,3$ and $a$ has order prime to both. Then $E_2=[E_2,a]$ acts trivially on $Q_-$, again a contradiction. Thus $A_2$ centralizes the image of $Q$ on every isotypic summand, and hence centralizes $Q$. Since this holds for every critical subgroup of $K_2$, we have $A_2=1$.

\subsection{An elementary abelian normal subgroup}

Let $S_0=P\cap O_{2',2}(K)$ and $N=N_K(S_0)$. Let $B=\langle A^g:g\in N\rangle$ be the normal closure of $A$ in $N$. Then $P\le N$, $A\le B\le S_0$ by Section \ref{sec:induction}, and $B$ is $a$-invariant and normal in $N$. For each critical subgroup $Q$ of $K$, the conjugates $A^g$ stabilize all the $Q$-isotypic summands and induce a group of order at most two on each $Q_i$. Also $A^g\triangleleft P^g$ and $B\le S_0\le P^g$, so $B$ normalizes $A^g$.

Since $B$ stabilizes each summand, it centralizes the image of $A^g$ on each $Q_i$. Thus $[B,A^g]$ centralizes every critical subgroup of $K$ and is trivial. Since the conjugates $A^g$ are elementary abelian and commute pairwise, $B$ is elementary abelian.

Let $D_0=B\cap C$. Both $E$ and $a$ normalize $D_0$, and $A\le D_0$. To complete the proof we shall need
\begin{equation}\label{eq:replacement}
[D_0,C]=1.
\end{equation}

Fix a critical subgroup $Q$. We have $Q=C_Q(A)[Q,A]$ by coprime action. The image of $C$ on $C_Q(A)$ is abelian since $C'=A$. It remains to consider the nontrivial images $Q_-=[Q_i,A]$ of $[Q,A]$, whose kernels have trivial intersection. Throughout the following argument $i$ ranges over the summands for which $[Q_i,A]\ne1$. Each such $W_i$ is stabilized by $C$.

For each such $i$, the elementary abelian group $D_0$ acts on $Q_-/Z(Q_-)$, with simultaneous eigenspaces $V_{ij}$. These form an orthogonal decomposition into nonzero nondegenerate spaces. It suffices to prove that $C$ stabilizes every $V_{ij}$. We shall associate a nonzero subspace of a section of $Y$ with each $V_{ij}$ and apply Lemma~\ref{lem:summands}.

Let $J_{ij}$ be the inversion operator associated with $V_{ij}$ as in Section~\ref{sec:critical}. Write $\delta_{ij}=J_{ij}-1$ for fixed $i$, and define
\[
 T_i=\sum_{j<k} W_i\delta_{ij}\delta_{ik},\qquad
 U_{ij}=\big((Y_i\cap W_i\delta_{ij})+T_i\big)/T_i.
\]
Write $W_i=(\bigotimes_j L_j)\otimes N$, using the tensor decomposition from Section~\ref{sec:critical}. For each $j$, let $I_j=[L_j,J_{ij}]$ and choose a complement $H_j$ in $L_j$. The direct sum decomposition obtained by expanding $\bigotimes_j (I_j\oplus H_j)$ shows that $W_i\delta_{ij}$ is the sum of the components with $I_j$ in position $j$. Similarly, $T_i$ is the sum of the components with at least two factors of the form $I_k$. It follows that the spaces $(W_i\delta_{ij}+T_i)/T_i$, and hence the $U_{ij}$, form a direct sum.

Each $U_{ij}$ is nonzero. By the action on the multiplicity space described in Section~\ref{sec:critical}, we can choose $0\ne u\in C_N(A)$ and $h\in A$ inducing inversion on $Q_-/Z(Q_-)$. Take a pure tensor $v$ with multiplicity vector $u$, a basis vector $e_t$ with $t\ne0$ in position $j$, and $e_0$ elsewhere. Then
\[
 v(h-1)=v\delta_{ij}\in Y_i\cap W_i\delta_{ij}.
\]
Its image modulo $T_i$ is nonzero since $e_0$ lies outside the image of inversion minus the identity in every other factor.

Now let
\[
 \mathcal U=\bigoplus_i\sum_j(Y_i\cap W_i\delta_{ij}),
 \qquad \mathcal T=\bigoplus_i T_i.
\]
Since $E$ and $a$ normalize both $D_0$ and $A$, they permute the spaces $V_{ij}$ and, by uniqueness, the corresponding operators $J_{ij}$. Thus $\mathcal U$ and $\mathcal T$ are invariant under $E\rtimes\langle a\rangle$. The natural projection onto $\bigoplus_i W_i/T_i$ induces an equivariant isomorphism
\[
 \mathcal U/(\mathcal U\cap\mathcal T)\ \cong\ \bigoplus_{i,j}U_{ij}.
\]
Since $\mathcal U\le Y$, this direct sum is a section of $Y$. As in the proof of \eqref{eq:central}, Lemma~\ref{lem:summands} applied to $E/A$ shows that $C$ stabilizes each $U_{ij}$. The correspondence between the $U_{ij}$ and the $V_{ij}$ respects the action of $C$, and the $U_{ij}$ are nonzero and distinct. Thus $C$ stabilizes every $V_{ij}$.

On each $V_{ij}$ the group $D_0$ acts by scalars. Thus $[D_0,C]$ acts trivially on $Q_-/Z(Q_-)$. The kernel on this space among center-preserving automorphisms has odd order, so $[D_0,C]$ centralizes $Q_-$.
Since the kernels on the $Q_i$ intersect trivially, $[D_0,C]$ centralizes $[Q,A]$. It also centralizes $C_Q(A)$, since $D_0\le C$ and the action of $C$ there is abelian. Hence it centralizes $Q$. As $Q$ was arbitrary, the critical subgroup property gives \eqref{eq:replacement}.

\subsection{The final contradiction}\label{sec:commutator}

Write $T=\overline K$ and $V_0=\overline B$. Since $S_0$ is a Sylow $2$-subgroup of $O_{2',2}(K)$, the Frattini argument gives $K=O_{2'}(K)N$. Thus $V_0\triangleleft T$. The map $K\to T$ is injective on $P$, so we identify $P$ and its subgroups with their images in $T$. In particular $A\le V_0\le U_2=O_2(T)$. Let
\[
Z=V_0\rtimes(T/V_0),
\]
where $T/V_0$ acts by conjugation. The induced action of $a$ on both factors defines a coprime action on $Z$.

We claim that $O_{2'}(Z)=1$. Indeed, $O_{2'}(Z)$ centralizes $V_0$. If its image in $T/V_0$ is $J/V_0$, then $J\triangleleft T$ and $V_0\le Z(J)$. By Schur--Zassenhaus, $J$ is the direct product of $V_0$ and its unique Hall $2'$-subgroup. This subgroup is normal in $T$, hence trivial. It follows that $J=V_0$, so $O_{2'}(Z)\le V_0$. As $V_0$ is a $2$-group, $O_{2'}(Z)=1$.

Let $L=[Z,a]$. Since $L\triangleleft Z$, we have $O_{2'}(L)=1$. Also $T=[T,a]$, so $L$ maps onto $T/V_0$ and hence onto $T/U_2$. The latter group is nontrivial since $\ell_2(T)=d\ge2$, and $O_2(T/U_2)=1$. Thus $L/O_2(L)$ maps onto $T/U_2$. As $L$ is soluble and nontrivial, $O_2(L)\ne1$, whence
\[
\ell_2(L)=1+\ell_2(L/O_2(L))\ge 1+\ell_2(T/U_2)=d.
\]

To bound $d([S_Z,a])$, note that $S_Z=V_0\rtimes(P/V_0)$ is an $a$-invariant Sylow $2$-subgroup of $Z$. Let $D=V_0\cap E$ and $E_0=EV_0/V_0$. Since $[V_0,E]\le D$ and $[V_0,a]\le D$, the subgroup $D\rtimes E_0$ is normal in $S_Z$ and $a$ centralizes the quotient. Hence $[S_Z,a]\le D\rtimes E_0$. Now $E_0^{(d-1)}=1$ since $A\le V_0$, and
\[
(D\rtimes E_0)^{(d-1)}
=[D,E^{(0)},\ldots,E^{(d-2)}]\le [V_0\cap C,C]=1
\]
by \eqref{eq:replacement}. Indeed, $D\le E$, so after $j$ brackets with $E,E',\ldots,E^{(j-1)}$ the subgroup is contained in $V_0\cap E^{(j)}$. For $j=d-2$ this is $V_0\cap C$. As $|Z|=|T|<|X|$, the minimality of $X$ gives
\[
 \ell_2(L)\le d([S_Z,a])\le d-1,
\]
contrary to $\ell_2(L)\ge d$. This completes the proof of Theorem~\ref{thm:relative}.
\popQED

\section{The \texorpdfstring{$\pi$}{pi}-length bound}\label{sec:application}

\subsection{The odd-prime case}\label{sec:odd}

\begin{lemma}\label{lem:odd}
Let $X$ be a finite group of odd order, $p$ an odd prime, $a$ an automorphism of order coprime to $|X|$, and $S$ an $a$-invariant Sylow $p$-subgroup. Then $\ell_p([X,a])\le d([S,a])$.
\end{lemma}
\begin{proof}
Suppose $X$ is a counterexample of least order. The reductions of Section~\ref{sec:preliminaries}, with $p$ in place of $2$, give $X=[X,a]$, $O_{p'}(X)=1$ and $[S,a]\ne1$. Let $U=O_p(X)$. The group $X/U$ acts faithfully on $V=U/\Phi(U)$. We show that every abelian normal subgroup $A$ of $S$ lies in $U$. The image of $A$ acts quadratically because $[U,A]\le U\cap A$ and $A$ is abelian. By the odd-order Hall--Higman theorem \cite[Theorem~B]{HH}, every element with quadratic minimal polynomial on this faithful characteristic-$p$ module lies in $O_p(X/U)=1$. Hence $A\le U$.

Let $R=[S,a]$ have derived length $d>0$. The last nontrivial derived subgroup $R^{(d-1)}$ is abelian and normal in $S$, so the preceding argument gives $R^{(d-1)}\le U$. Hence $d(RU/U)\le d-1$. Induction applied to $X/U$ yields
\[
\ell_p(X)=1+\ell_p(X/U)\le 1+d(RU/U)\le d.
\]
This contradicts the choice of $X$.
\end{proof}

\subsection{Towers}\label{sec:towers}

We use towers in the sense of \cite[Definition~3.1]{CJS}, a special case of \cite[Definition~1.1]{Turull}. Let $P_1,\ldots,P_n$ be prime-power subgroups, with $P_i$ a $p_i$-group, $p_i\ne p_{i+1}$, and $P_i$ normalizing $P_j$ whenever $i<j$. Define the effective quotients from the bottom upwards by
\[
 E_n=P_n,\qquad E_i=P_i/C_{P_i}(E_{i+1})\quad(i<n).
\]
The sequence is a tower if all $E_i$ are nontrivial. Equivalently, $E_1\ne1$.

An equivalent condition in terms of successive commutator subgroups will be convenient. Given $B_1\le P_1$, define $B_{i+1}=[P_{i+1},B_i]$. By definition, $B_i$ has nontrivial image in $E_i$ precisely when $B_{i+1}$ has nontrivial image in $E_{i+1}$. Thus for $B_1=P_1$ the tower condition is simply $B_n\ne1$.

We shall use two consequences of this observation.

First, if the entries alternate between $\sigma$-groups and $\sigma'$-groups, their $\sigma$-entries number at most $\ell_\sigma(G)$. Indeed, in the upper $\sigma',\sigma$-series of $G$, the first term containing $B_i$ has a factor of the same type as $B_i$. By normality this term also contains $B_{i+1}$, which lies in the preceding term since it has the opposite type. Thus the corresponding factors are distinct.

Second, if $L\triangleleft G$ and $B_1=L\cap P_1$ has nontrivial image in $E_1$, then $L$ contains a tower with the same primes. Indeed all $B_i$ are nontrivial and lie in $L$. Inductively each $B_i$ is normalized by the earlier $B_j$, and $[B_{i+1},B_i]=B_{i+1}$ by coprime action. The same criterion applied to the $B_i$ proves the assertion.

\begin{lemma}\label{lem:tower}
If $G$ is soluble and $k=\ell_\pi(G)>0$, then $G$ has a tower alternating between $\pi$-groups and $\pi'$-groups, beginning and ending with $\pi$-groups and having exactly $k$ $\pi$-entries.
\end{lemma}
\begin{proof}
First, towers lift through any epimorphism. Choose a Sylow subgroup of the appropriate prime in the inverse image of the bottom entry. It maps onto that entry, and by the Frattini argument its normalizer maps onto the normalizer of the bottom entry. Repeat inside this normalizer for the preceding entries. The resulting sequence satisfies the normalization and prime conditions. Its successive commutator subgroups map onto the corresponding subgroups of the given tower, so its last commutator subgroup is nontrivial.

For any set of primes $\sigma$, we first prove that if $G\ne1$ and $O_{\sigma'}(G)=1$, there is a tower with one entry for each nontrivial factor of the upper $\sigma',\sigma$-series. The entries correspond in reverse order to these factors, and their primes lie in $\sigma$ or $\sigma'$ according to the corresponding factor. We argue by induction on $|G|$ for all sets $\sigma$. Let $N=O_\sigma(G)$. Since $1\ne F(G)\le N$, the case $N=G$ follows by taking any nontrivial Sylow subgroup.

If $N<G$, then $O_\sigma(G/N)=1$. The nontrivial terms above $N$ correspond to those of the upper $\sigma,\sigma'$-series of $G/N$. By induction with $\sigma'$ in place of $\sigma$, we obtain a tower in $G/N$, which lifts to $G$. Its bottom entry $P_n$ is a $\sigma'$-group. With $B_1=P_1$ as above, $1\ne B_n\le P_n$. Since $C_G(F(G))\le F(G)$, some Sylow subgroup $Q$ of $F(G)$ satisfies $[Q,B_n]\ne1$. This $Q$ is normal in $G$, so appending it gives the required tower.

Finally apply the claim to $G/O_{\pi'}(G)$ and lift to $G$. If the first entry is a $\pi'$-group, omit it. This leaves the effective quotients below it unchanged.
\end{proof}

\subsection{Proof of Theorem~\ref{thm:main}}\label{sec:propagation}
\pushQED{\qed}

By the odd case cited in the introduction, we may assume that $2\in\pi$. Then $G$ is soluble, since its $\pi$-factors are soluble and its $\pi'$-factors have odd order and are soluble by Feit--Thompson~\cite{FT}.

Let $k=\ell_\pi(G)>0$, the case $k=0$ being immediate. In the tower of Lemma~\ref{lem:tower}, delete each $\pi'$-entry $P_i$ between two entries of different primes in $\pi$. This preserves the tower condition. Indeed, an element of $P_{i-1}$ centralizing $E_{i+1}$ also centralizes the image $E_i$ of $P_i$ in $\operatorname{Aut}(E_{i+1})$. Hence the new effective quotient of $P_{i-1}$ maps onto the old one, and the same holds successively for all earlier entries. Denote the resulting tower by $\mathcal T_0$.

Partition $\mathcal T_0$ according to the primes of its $\pi$-entries. For $p\in\pi$, a maximal $p$-block consists of successive $\pi$-entries at the prime $p$, together with the intervening $\pi'$-entries. Thus a maximal $p$-block containing $m$ $\pi$-entries contains exactly $m-1$ intervening $\pi'$-entries, and two successive blocks correspond to different primes $p, q\in \pi$.

Let $H_0$ be the product of the $\pi$-entries of $\mathcal T_0$. Since each group normalizes all later groups, $H_0$ is a $\pi$-subgroup and hence lies in a Hall $\pi$-subgroup of $G$. It is enough to prove
\[
H_0^{(k-1)}\ne1.
\]

Consider a maximal $p$-block $\mathcal B$ containing $m$ entries at $p\in\pi$, and let $s$ be the total number of $\pi$-entries in the preceding blocks. Let $M$ be the product of the entries of $\mathcal B$, $S_p$ the product of its $p$-entries and $T_{\pi'}$ the product of the intervening $\pi'$-entries. Since earlier entries normalize later entries, $M=S_pT_{\pi'}$. In particular, $S_p$ is a Sylow $p$-subgroup of $M$.

Write $V_{\mathcal B}$ for the effective quotient of the first entry of $\mathcal B$ in $\mathcal T_0$. If $\mathcal B^+$ is the next block, let $M_0=M/C_M(V_{\mathcal B^+})$. For the last block let $M_0=M$. The images of the entries of $\mathcal B$ form a tower in $M_0$ with the same effective quotients as in $\mathcal T_0$. To see this in the nonlast case, write $\mathcal B=(P_i,\ldots,P_j)$ and $K_0=C_M(V_{\mathcal B^+})$. The image of $P_j$ is $P_j/(P_j\cap K_0)=E_j$. Inductively, if the image of $P_{h+1}$ has effective quotient $E_{h+1}$, then $P_h\cap K_0$ centralizes $E_{h+1}$, because $K_0$ is normal in $M$ and $[P_{h+1},P_h\cap K_0]\le P_{h+1}\cap K_0$. Thus the effective quotient of the image of $P_h$ is $P_h/C_{P_h}(E_{h+1})=E_h$. This proves the assertion by descending induction. The last block needs no quotient.

We prove by induction over the blocks that there is a $p$-element in $H_0^{(s+m-1)}\cap S_p$ with nontrivial image in $M_0$. Thus, except in the last block, this element acts nontrivially on the first effective quotient of the next block. For the first block take $R=S_p$. By Section~\ref{sec:towers} and the Sylow derived-length bound~\cite{Bryukhanova,HH}, we obtain
\[
m\le\ell_p(M_0)\le d(\overline R),
\]
where $\overline R$ denotes the image of $R$ in $M_0$.

For a later block, let $q$ be the prime of the preceding block. The induction hypothesis supplies a $q$-element $a\in H_0^{(s-1)}$ in the product of the $q$-entries of that block, acting nontrivially on $V_{\mathcal B}$. Since $q\in\pi$ and $q\ne p$, the action of $a$ on $M$ is coprime. It normalizes every entry of the block and preserves the kernel defining $M_0$. Set $R=[S_p,a]$. As $H_0^{(s-1)}\triangleleft H_0$, we have $R\le H_0^{(s-1)}$, and coprime action gives
\[
R=[R,a]\le H_0^{(s)}.
\]
Write $\overline P_1$ for the image in $M_0$ of the first entry of the block. Then $[\overline P_1,a]$ has nontrivial image in $V_{\mathcal B}$. By the second consequence in Section~\ref{sec:towers}, $[M_0,a]\triangleleft M_0$ contains a tower with the same primes as $\mathcal B$, so its $p$-length is at least $m$.

If $p$ is odd, $M_0$ has odd order since $2\in\pi$. We may therefore apply Theorem~\ref{thm:relative} for $p=2$ and Lemma~\ref{lem:odd} for odd $p$, obtaining
\[
m\le\ell_p([M_0,a])\le d([\overline S_p,a])=d(\overline R).
\]

In the first block $s=0$, and in all later blocks the preceding argument gives $R\le H_0^{(s)}$. In either case $d(\overline R)\ge m$. Hence $R^{(m-1)}\le H_0^{(s+m-1)}\cap S_p$ has nontrivial image in $M_0$, as required. For the last block $s+m=k$, so $H_0^{(k-1)}\ne1$.

Since all Hall $\pi$-subgroups are conjugate and $H_0$ is contained in one of them,
\[
 d(H)\ge d(H_0)\ge k=\ell_\pi(G).\qedhere
\]
\popQED

\section*{Acknowledgments}
This work was funded by the Suqian Sci \& Tech Program (No. K202432). AI tools  were  used for mathematical exploration and editorial assistance. The author checked the final arguments and is responsible for the contents of the paper.

\end{document}